\documentclass[12pt]{amsart}

\usepackage{amsmath,amssymb,amsthm}
\usepackage{enumitem}
\IfFileExists{microtype.sty}{\usepackage{microtype}}{}
\IfFileExists{calrsfs.sty}{\usepackage{calrsfs}}{}
\DeclareMathAlphabet{\pazocal}{OMS}{zplm}{m}{n}
\usepackage[hidelinks]{hyperref}

\title[On a question of Bazzoni, Cort\'es-Izurdiaga and Estrada]
{On a question of Bazzoni, Cort\'es-Izurdiaga and Estrada}
\author{Ilias Kaperonis}
\email{kaperonn@math.uoa.gr}

\newtheorem{Lemma}{Lemma}[section]
\newtheorem{Proposition}[Lemma]{Proposition}
\newtheorem{Theorem}[Lemma]{Theorem}
\newtheorem{Corollary}[Lemma]{Corollary}
\newtheorem{Remark}[Lemma]{Remark}

\newtheorem*{theoremstar}{Theorem}

\DeclareMathOperator{\Hom}{Hom}
\DeclareMathOperator{\im}{im}

\DeclareMathOperator{\Ext}{Ext}

\begin{document}

\begin{abstract}
Bazzoni, Cort\'es-Izurdiaga and Estrada asked whether
every absolutely pure Gorenstein injective module is
injective. In this paper, we provide a negative answer
to this question by constructing a left and right
coherent ring $R$ and an absolutely pure
Gorenstein injective left $R$-module which is not
injective. Our construction uses a quotient of the
path algebra of an infinite quiver over a commutative
von Neumann regular ring constructed by Dai and Hu.
\end{abstract}
\maketitle

\section{Introduction}

Every injective module is both absolutely pure and
Gorenstein injective. In \cite[Question~4.11]{BCE},
Bazzoni, Cort\'es-Izurdiaga and Estrada asked whether
every absolutely pure Gorenstein injective module is
injective. A partial affirmative answer to this question
is given in \cite[Proposition~4.12]{BCE} under additional
finiteness assumptions on the ring.

In this paper, we provide a negative answer to this
question, even in the case of coherent rings. More
precisely, we obtain the following result
(see Theorem~\ref{thm:main}).

\begin{theoremstar}
There exists a left and right coherent ring $R$ and a
strongly FP-injective Gorenstein injective left $R$-module
which is not injective.
\end{theoremstar}

A central role in the construction of our counterexample
is played by the existence of a nonzero commutative von
Neumann regular ring $B$ such that
\[
    \Ext_B^q(V,B)=0
\]
for every injective left $B$-module $V$ and every $q\geq 0$,
where $\Ext_B^0=\Hom_B$. The existence of such a ring was
established recently by Dai and Hu
\cite[Proposition~4.3]{DaiHu}.

The contents of the paper are as follows. In Section 2,
we establish the notation and terminology that will be
used in the sequel and recall some properties of path
algebras and their quotients. In Section 3, we construct
a ring $R$ from an infinite quiver over a commutative
coherent ring $B$ and show that $R$ is both left and right
coherent. In Section 4, using the aforementioned result
of Dai and Hu, we construct a strongly FP-injective
Gorenstein injective left $R$-module which is not
injective.

\section{Preliminaries}\label{sec:preliminaries}

Throughout, rings are associative with identity, except for path
algebras of infinite quivers and their quotients, for which we shall
explicitly adjoin an identity. All modules over rings with identity are
unital. Unless otherwise specified, modules are left modules. For a
ring $R$, we denote the category of left $R$-modules by $R\text{-}\mathrm{Mod}$.

\subsection{Complexes and the Hom complex}

All complexes in this paper are cochain complexes. For complexes $P$ and $U$
of modules over a commutative ring $B$, we denote their Hom-complex by $\Hom_B^\bullet(P,U)$, whose
degree $n$ component is
\[
    \Hom_B^\bullet(P,U)^n
    =\prod_{i\in\mathbb Z}\Hom_B(P^i,U^{i+n}).
\]
For $h=(h_i)_{i\in\mathbb Z}$ of degree $n$, its
differential is given by
\[
    (dh)_i=d_U^{i+n}h_i-(-1)^n h_{i+1}d_P^i.
\]
With this convention, $d^2=0$. 

A complex $U$ of left $B$-modules is called
\emph{K-injective} if the complex
$\Hom_B^\bullet(C,U)$ is exact for every exact
complex $C$ of left $B$-modules. It is well known
that every bounded-below complex of injective
left $B$-modules is K-injective (see \cite[Corollary 10.4.7]{Weibel}).Additionally if $U$ is K-injective, then the functor
$\Hom_B^\bullet(-,U)$ sends quasi-isomorphisms
to quasi-isomorphisms.

If $P$ is a complex of $B$-$R$-bimodules and $U$
is a complex of left $B$-modules, then
$\Hom_B^\bullet(P,U)$ is a complex of left
$R$-modules, with the left action given by
\[
    (rh_i)(p)=h_i(pr).
\]
For any left $R$-module $X$, tensor--Hom adjunction (see \cite[Lemma 4.3.13]{Krause})
gives an isomorphism of complexes of $B$-modules
\[
    \Hom_R(X,\Hom_B^\bullet(P,U))
    \cong \Hom_B^\bullet(P\otimes_R X,U).
\]
Here $P\otimes_R X$ is the complex obtained by
tensoring degreewise, and the isomorphism sends $g$
in degree $n$ to the family of maps
\[
    P^i\otimes_R X\longrightarrow U^{i+n},
    \qquad p\otimes x\longmapsto g(x)_i(p).
\]

\subsection{FP-injective and strongly FP-injective modules}
A left $R$-module $M$ is called \emph{FP-injective} (or
\emph{absolutely pure}) if $ \Ext_R^1(F,M)=0$
   for every finitely presented left $R$-module $F$. In the case that
$\Ext_R^i(F,M)=0$
     for every finitely presented left $R$-module $F$ and every $i>0$ then we call $M$ \emph{strongly FP-injective}.

Recall that a ring $R$ is left coherent if every finitely generated
left ideal of $R$ is finitely presented. Equivalently, the kernel of
every homomorphism between finitely generated free left $R$-modules is
finitely generated. Over a left coherent ring every finitely presented
left module admits a projective resolution consisting of finitely
generated free modules. Hence, by dimension shifting, the classes of
FP-injective and strongly FP-injective left $R$-modules coincide.

\subsection{Gorenstein injective modules}
A complex $I$ of injective left $R$-modules
\[
    \cdots\longrightarrow I^{-1}\xrightarrow{d^{-1}}I^0
    \xrightarrow{d^0}I^1\longrightarrow\cdots
\]
is called \emph{totally acyclic} if it is exact and the complex
$\Hom_R(E,I)$ is exact for every injective left $R$-module $E$.
A left $R$-module $G$ is called \emph{Gorenstein injective} if there
exists a totally acyclic complex $I$ of injective left $R$-modules
such that $G\cong\ker d^0$.

\subsection{Von Neumann regular rings}
A ring $B$ is called \emph{von Neumann regular} if for every $b\in B$
there exists $c\in B$ such that $b=bcb$. It is well known that the
following conditions are equivalent:
\begin{enumerate}[label=\textup{(\roman*)}]
    \item $B$ is von Neumann regular.
    \item Every left $B$-module is flat.
    \item Every finitely presented left $B$-module is projective.
    \item Every left $B$-module is strongly FP-injective.
\end{enumerate}
Moreover, a von Neumann regular ring is left and right coherent.
In particular, kernels, images and cokernels of homomorphisms between
finitely presented $B$-modules are finitely presented and projective.

\subsection{Quivers and path algebras}\label{subsec:quiver}
A \emph{quiver} $Q=(Q_0,Q_1,s,t)$ consists of a set $Q_0$ of vertices,
a set $Q_1$ of arrows and two maps $s,t:Q_1\longrightarrow Q_0$ assigning
to each arrow its source and target, respectively. A path of length
$n\geq 1$ is a sequence of arrows
\[
    v_0\xrightarrow{\alpha_1}v_1\xrightarrow{\alpha_2}\cdots
    \xrightarrow{\alpha_n}v_n.
\]
We write this path as $\alpha_n\cdots\alpha_1$. Its source is $v_0$
and its target is $v_n$. At each vertex $v$ we also have the
\emph{trivial path} $e_v$ of length zero, with source and target
both equal to $v$.

Let $B$ be a nonzero commutative ring with identity. The \emph{path
algebra} $BQ$ is the free $B$-module on the set of all paths in $Q$.
Multiplication is defined on paths by
\[
    pq=
    \begin{cases}
        \text{the path obtained by following $q$ and then $p$},
          & \text{if }s(p)=t(q),\\
        0,& \text{otherwise},
    \end{cases}
\]
and extended $B$-bilinearly. Thus the $e_v$ are pairwise orthogonal
idempotents and $e_{t(p)}p=p=pe_{s(p)}$ for every path $p$.
If $Q_0$ is finite, then $\sum_{v\in Q_0}e_v$ is the identity of $BQ$.

In this paper we consider the quiver
\[
    Q\colon\quad 0\xrightarrow{a_0}1\xrightarrow{a_1}2
    \xrightarrow{a_2}3\xrightarrow{a_3}\cdots.
\]
For $i<j$ there is precisely one path from $i$ to $j$, namely
$a_{j-1}\cdots a_i$, of length $j-i$. The only path from $i$ to
itself is $e_i$. For instance, $a_1a_0$ is the path from $0$ to $2$,
whereas $a_0a_1=0$.

Every element of $BQ$ is a finite $B$-linear combination of paths.
Hence, given finitely many elements of $BQ$, we may choose $N$ so
that all the paths occurring in them have both endpoints in
$\{0,\ldots,N\}$. Writing $f_N=e_0+\cdots+e_N$, we then have
$f_Nx=x=xf_N$ for each of these elements $x$. On the other hand,
$x e_{N+1}=0$. It follows that $BQ$ has no identity.

\subsection{Quotients of path algebras and adjoining an identity}
\label{subsec:quotient}
Let $\mathfrak{a}$ be the two-sided ideal of $BQ$ generated by the
arrows. Then $\mathfrak{a}$ is spanned over $B$ by the paths of
positive length, and $\mathfrak{a}^2$ is spanned over $B$ by the
paths of length at least two.

For the quiver
\[
Q:\quad
0\xrightarrow{a_0}1\xrightarrow{a_1}2
\xrightarrow{a_2}3\xrightarrow{a_3}\cdots,
\]
the paths of length two are precisely the $a_{i+1}a_i$, $i\geq 0$.
Hence, in the quotient $A=BQ/\mathfrak{a}^2$, we have
\[
a_{i+1}a_i=0 \qquad (i\geq 0).
\]
We use the same symbols for the trivial paths and arrows and their
images in $A$. These images form a $B$-basis of $A$. The only
nonzero products of two basis elements are
\[
    e_i^2=e_i,\qquad e_{i+1}a_i=a_i=a_ie_i
    \qquad (i\geq 0).
\]
As in the case of $BQ$, no element of $A$ acts as an identity on
all the $e_i$.

Recall that for a $B$-algebra $C$ without identity, one adjoins
an identity by endowing the $B$-module $B\oplus C$ with the
multiplication
\[
    (b,x)(b',x')=(bb',bx'+b'x+xx').
\]
The resulting ring has identity $(1,0)$ and contains the
commutative ring $B$ as a central subring and $C$ as a
two-sided ideal via the natural inclusions.

\section{The construction of a coherent ring}
\label{sec:construction}

Let $B$ be a nonzero commutative coherent ring with identity and let
$A=BQ/\mathfrak a^2$ be as in Subsection~\ref{subsec:quotient}.
Adjoining an identity to $A$ as described there, we obtain a ring $R$ with
\[
    R=B\oplus\bigoplus_{i\geq 0}Be_i
          \oplus\bigoplus_{i\geq 0}Ba_i(=B\oplus A)
    \qquad\text{as a $B$-module}.
\]
Right multiplication by $e_i$ fixes the paths starting at $i$ and
annihilates the other paths. In addition, right multiplication by $e_i$ on $B\oplus 0\le R$ gives $(B\oplus 0)e_i=0\oplus Be_i$ since $(b,0)(0,e_i)=(b\cdot0,be_i+0\cdot0 +0\cdot e_i)=(0,be_i)$. Similarly, left multiplication by $e_i$ selects the paths ending
at $i$ and gives $e_i(B\oplus 0)=0\oplus Be_i$, since
$(0,e_i)(b,0)=(0,be_i)$. Since no arrow ends at $0$, we have
as $B$-modules
\begin{equation}\label{eq:vertex-ideals}
    Re_i=Be_i\oplus Ba_i\quad(i\geq 0),\qquad
    e_0R=Be_0,\qquad
    e_iR=Be_i\oplus Ba_{i-1}\quad(i\geq 1).
\end{equation}

\begin{Lemma}\label{lem:decomposition}
Let $m,n$ be positive integers and let $\varphi:R^m\longrightarrow R^n$
be a homomorphism of left $R$-modules, and let $u_1,\ldots,u_m$ be the
canonical basis of $R^m$. There exists $N\geq 0$ such that, putting
$f=e_0+\cdots+e_N$, we have
\[
    \varphi(u_i)\in (B+fRf)^n
    \qquad(1\leq i\leq m).
\]
Moreover, the decomposition $R=Rf\oplus R(1-f)$ induces a decomposition
$\varphi=\varphi_1\oplus\varphi_2$, where
\[
    \varphi_1:(Rf)^m\longrightarrow (Rf)^n,\qquad
    \varphi_2:(R(1-f))^m\longrightarrow (R(1-f))^n.
\]
\end{Lemma}

\begin{proof}
Every coordinate of each $\varphi(u_i)$ is a finite $B$-linear
combination of $1$, trivial paths and arrows.
Since there are finitely many such coordinates, we may choose $N$
such that the sources and targets of all the paths occurring in them
belong to $\{0,\ldots,N\}$.

Putting $f=e_0+\cdots+e_N$, we have $fp=pf=p$ for each such path $p$.
Hence $\varphi(u_i)\in (B+fRf)^n$ for every $1\leq i\leq m$.
Since $B$ is central in $R$, every element of $B+fRf$ commutes with $f$.

As $f$ is an idempotent, we have $R=Rf\oplus R(1-f)$ as left
$R$-modules. Moreover, $(Rf)^m$ is generated by
$fu_1,\ldots,fu_m$, whereas $(R(1-f))^m$ is generated by
$(1-f)u_1,\ldots,(1-f)u_m$.

For every $1\leq i\leq m$, we have
\[
    \varphi(fu_i)=f\varphi(u_i)=\varphi(u_i)f\in (Rf)^n
\]
and, similarly,
\[
    \varphi((1-f)u_i)=\varphi(u_i)(1-f)\in (R(1-f))^n.
\]
Thus $\varphi$ restricts to the required homomorphisms
$\varphi_1$ and $\varphi_2$.
\end{proof}

\begin{Proposition}\label{prop:coherence}
The ring $R$ is left coherent.
\end{Proposition}

\begin{proof}
Let $\varphi:R^m\longrightarrow R^n$ be a homomorphism.
By Lemma~\ref{lem:decomposition}, there is an idempotent
$f=e_0+\cdots+e_N$ such that $\varphi=\varphi_1\oplus\varphi_2$, with
\[
    \varphi_1:(Rf)^m\longrightarrow (Rf)^n,\qquad
    \varphi_2:(R(1-f))^m\longrightarrow (R(1-f))^n.
\]

By \eqref{eq:vertex-ideals}, $Rf$ is finitely generated and free over $B$.
Hence, by coherence of $B$, $\ker\varphi_1$ is finitely
generated over $B$ and therefore over $R$.

Let $\pi:R\longrightarrow B$ be the natural projection and let
$\psi:B^m\longrightarrow B^n$ be the homomorphism induced by $\varphi$
through $\pi$. Denote by $u_1,\ldots,u_m$ the canonical basis of $R^m$.
By Lemma~\ref{lem:decomposition}, we may write
\[
    \varphi(u_i)=b_i+y_i,
\]
where $b_i\in B^n$ and $y_i\in (fRf)^n$.
Thus $\psi(\pi^m(u_i))=b_i$.

Since $(1-f)fRf=0$, we have
\[
    \begin{aligned}
    \varphi_2((1-f)u_i)&=(1-f)\varphi(u_i)\\
                      &=(1-f)b_i\\
                      &=(1-f)\psi(\pi^m(u_i)).
    \end{aligned}
\]
Hence, under the natural identifications
\[
    R(1-f)\otimes_B B^m\cong (R(1-f))^m,\qquad
    R(1-f)\otimes_B B^n\cong (R(1-f))^n,
\]
the map $\varphi_2$ identifies with $\operatorname{id}_{R(1-f)}\otimes_B\psi$.

Since $R$ is free over $B$ and $R(1-f)$ is a direct summand of $R$
as a $B$-module, $R(1-f)$ is flat over $B$. Tensoring the exact sequence
\[
    0\longrightarrow\ker\psi\longrightarrow B^m
    \xrightarrow{\psi}B^n
\]
with $R(1-f)$ yields
\[
    \ker\varphi_2\cong R(1-f)\otimes_B\ker\psi.
\]

By coherence of $B$, the module $\ker\psi$ is finitely generated over $B$.
If $k_1,\ldots,k_t$ generate $\ker\psi$, then the elements
\[
    (1-f)\otimes k_1,\ldots,(1-f)\otimes k_t
\]
generate $R(1-f)\otimes_B\ker\psi$ over $R$.
Consequently, both $\ker\varphi_1$ and $\ker\varphi_2$ are finitely
generated over $R$, and so is $\ker\varphi=\ker\varphi_1\oplus\ker\varphi_2$.
Therefore $R$ is left coherent.
\end{proof}

Although only left coherence is used in the arguments of Section~4,
the proof of Proposition~\ref{prop:coherence} is symmetric and yields
the following corollary.

\begin{Corollary}
The ring $R$ is also right coherent.
\end{Corollary}

In fact, the coherence of $R$ is not needed to establish the existence
of the strongly FP-injective Gorenstein injective noninjective module
constructed in Section~4. Left coherence is used only to deduce
strong FP-injectivity from absolute purity. However, the computation
in the proof of Proposition~4.3 applies equally to
$\operatorname{Ext}_R^n(F,G)$ for every $n>0$.
The significance of the preceding results is that our counterexample
can be constructed over a ring which is both left and right coherent.
\section{The counterexample}
\label{sec:counterexample}

By \cite[Proposition~4.3]{DaiHu}, there exists a faithfully flat
inclusion $B\hookrightarrow T$ of nonzero commutative von Neumann
regular rings such that
\begin{equation}\label{eq:DaiHu}
    \Ext_B^q(T,B)=0\qquad (q\geq 0),
\end{equation}
where $\Ext_B^0=\Hom_B$. 

For our construction, we shall only make use of the second assertion of
\cite[Proposition~4.3]{DaiHu}, which we state as the following lemma.

\begin{Lemma}\label{lem:base-ring}
For every injective $B$-module $V$ and every $q\geq 0$,
\[
    \Ext_B^q(V,B)=0.
\]
\end{Lemma}

For the remainder of the paper, let $B$ be the ring considered
above and let $R$ be the ring constructed in
Section~\ref{sec:construction}.

We shall construct a strongly FP-injective Gorenstein injective
left $R$-module $G$ which is not injective.

\subsection{The construction of the module
\texorpdfstring{$G$}{G}}

Choose an injective resolution
\[
    0\longrightarrow B\longrightarrow U^0
    \longrightarrow U^1\longrightarrow U^2
    \longrightarrow\cdots
\]
of $B$ as a left $B$-module, and denote by $U$ the
complex of injective left $B$-modules, with $U^i=0$
for $i<0$. Since $U$ is bounded below, it is
K-injective over $B$. By Lemma~\ref{lem:base-ring},
the complex $\Hom_B(V,U)$ of $B$-modules is exact
for every injective left $B$-module $V$.

Consider the complex $P$ of $B$-$R$-bimodules
\[
    0\longrightarrow
    \underbrace{e_0R}_{\text{degree }0}
    \xrightarrow{d_P^0}
    \underbrace{e_1R}_{\text{degree }1}
    \xrightarrow{d_P^1}
    \underbrace{e_2R}_{\text{degree }2}
    \xrightarrow{d_P^2}\cdots,
\]
where $P^i=e_iR$ for $i\geq 0$ and $P^i=0$ for
$i<0$, with differentials given by
\[
    d_P^i(x)=a_ix\qquad(i\geq 0).
\]
Since $B$ is central in $R$, these are homomorphisms
of $B$-$R$-bimodules. Moreover, since $a_{i+1}a_i=0$
for every $i\geq 0$, we have $d_P^{i+1}d_P^i=0$.
Each $P^i$ is a projective right $R$-module.

By \eqref{eq:vertex-ideals}, as a complex of left
$B$-modules, $P$ takes the form
\[
    0\longrightarrow
    \underbrace{Be_0}_{\text{degree }0}
    \xrightarrow{d_P^0}
    \underbrace{Be_1\oplus Ba_0}_{\text{degree }1}
    \xrightarrow{d_P^1}
    \underbrace{Be_2\oplus Ba_1}_{\text{degree }2}
    \xrightarrow{d_P^2}\cdots.
\]
Since
\[
    d_P^i(e_i)=a_i\quad(i\geq 0),\qquad
    d_P^i(a_{i-1})=0\quad(i\geq 1),
\]
we have $\ker d_P^0=0$ and
\[
    \ker d_P^i=Ba_{i-1}=\im d_P^{i-1}
    \qquad(i\geq 1).
\]
Consequently, $P$ is exact as a complex of left
$B$-modules (in fact, it is split exact).

We now consider the complex of left $R$-modules
\[
    J=\Hom_B^\bullet(P,U),
\]
whose degree $n$ component is
\[
    J^n=\prod_{i\geq 0}\Hom_B(e_iR,U^{i+n})
    \qquad(n\in\mathbb Z).
\]
Since $P$ is exact over $B$ and $U$ is K-injective
over $B$, the complex $J$ is exact as a complex
of left $B$-modules and hence also as a complex
of left $R$-modules.

We define the left $R$-module $G$ by
\begin{equation}\label{eq:module-G}
    G=Z^0(J)=\ker d_J^0.
\end{equation}

\subsection{Injectivity of the terms of
\texorpdfstring{$J$}{J}}

\begin{Lemma}\label{lem:injective-terms}
For every $n\in\mathbb Z$, the left $R$-module
$J^n$ is injective.
\end{Lemma}

\begin{proof}
For every $i\geq 0$ and every left $R$-module $X$,
tensor--Hom adjunction gives
\[
    \Hom_R(X,\Hom_B(e_iR,U^{i+n}))
    \cong
    \Hom_B(e_iR\otimes_R X,U^{i+n}).
\]
Since $e_i$ is an idempotent, $e_iR$ is a projective
right $R$-module by the decomposition
$R=e_iR\oplus(1-e_i)R$, so the functor $e_iR\otimes_R-$ is exact. Moreover,
$U^{i+n}$ is an injective left $B$-module.
Consequently, $\Hom_B(e_iR,U^{i+n})$ is an
injective left $R$-module.

Since products of injective left $R$-modules
are injective, the left $R$-module
\[
    J^n=\prod_{i\geq 0}\Hom_B(e_iR,U^{i+n})
\]
is injective.
\end{proof}

Since $J$ is exact and $G=\ker d_J^0$, we obtain
an injective resolution of $G$ over $R$
\[
    0\longrightarrow G\longrightarrow J^0
    \longrightarrow J^1\longrightarrow\cdots.
\]

\subsection{Absolute purity of \texorpdfstring{$G$}{G}}

For every left $R$-module $X$, under the natural
isomorphisms
\[
    e_iR\otimes_R X\cong e_iX\qquad(i\geq 0),
\]
the complex $P\otimes_R X$ of left $B$-modules
takes the form
\[
    0\longrightarrow
    \underbrace{e_0X}_{\text{degree }0}
    \xrightarrow{a_0\cdot-}
    \underbrace{e_1X}_{\text{degree }1}
    \xrightarrow{a_1\cdot-}
    \underbrace{e_2X}_{\text{degree }2}
    \xrightarrow{a_2\cdot-}\cdots.
\]
By tensor--Hom adjunction, we have an isomorphism
of complexes of left $B$-modules
\begin{equation}\label{eq:tensor-hom}
    \Hom_R(X,J)\cong
    \Hom_B^\bullet(P\otimes_R X,U).
\end{equation}

\begin{Proposition}\label{prop:absolute-purity}
The left $R$-module $G$ is absolutely pure.
\end{Proposition}

\begin{proof}
Let $F$ be a finitely presented left $R$-module
and consider a finite presentation
\[
    R^m\longrightarrow R^n
    \longrightarrow F\longrightarrow 0.
\]
Applying the functor $e_iR\otimes_R-$, we obtain
an exact sequence of left $B$-modules
\[
    (e_iR)^m\longrightarrow(e_iR)^n
    \longrightarrow e_iF\longrightarrow 0.
\]
Since $e_iR$ is finitely generated and free over
$B$, the left $B$-module $e_iF$ is finitely presented.

By coherence of $B$, the kernels and images of
the differentials of $P\otimes_R F$, as well as the
cohomology modules $H^i(P\otimes_R F)$, are finitely
presented left $B$-modules. Since $B$ is von
Neumann regular, these modules are projective
over $B$.

Consequently, $P\otimes_R F$ is a Cartan--Eilenberg
projective complex of left $B$-modules. By
\cite[Proposition~3.4]{Enochs}, it is isomorphic
to the direct sum of the complex $H$ given by
\[
    H^i=H^i(P\otimes_R F)\qquad(i\in\mathbb Z),
\]
with zero differentials, and a contractible complex
$K$ of left $B$-modules.

Since $U$ is K-injective over $B$, the complex
$\Hom_B^\bullet(K,U)$ is exact. Hence, by
\eqref{eq:tensor-hom}, we have
\[
\begin{aligned}
\operatorname{Ext}_R^1(F,G)
&\cong H^1\operatorname{Hom}_R(F,J)\\
&= H^1\operatorname{Hom}_R
    \bigl(F,\operatorname{Hom}_B^\bullet(P,U)\bigr)\\
&\cong H^1\operatorname{Hom}_B^\bullet(P\otimes_R F,U)\\
&\cong H^1\operatorname{Hom}_B^\bullet(H,U)\\
&\cong \prod_{i\geq 0}
    H^{i+1}\operatorname{Hom}_B(H^i,U)\\
&= \prod_{i\geq 0}
    H^{i+1}\operatorname{Hom}_B(H^i(P\otimes_R F),U)\\
&\cong \prod_{i\geq 0}
    \operatorname{Ext}_B^{i+1}(H^i(P\otimes_R F),B)\\
&=0.
\end{aligned}
\]
The last equality follows from the projectivity
of each $H^i(P\otimes_R F)$ over $B$. Therefore
$G$ is absolutely pure.
\end{proof}

Since $R$ is left coherent by
Proposition~\ref{prop:coherence}, we obtain
the following corollary.

\begin{Corollary}
The left $R$-module $G$ is strongly FP-injective.
\end{Corollary}

\subsection{Gorenstein injectivity of
\texorpdfstring{$G$}{G}}

Recall that $a_0e_0=a_0$ and $Ra_0=Ba_0$.
Hence $Ba_0$ is a left $R$-submodule of $Re_0$.
Let $L=Re_0/Ba_0$. By \eqref{eq:vertex-ideals},
$L\cong B$ as $B$-modules.
Consider the following exact sequence of left $R$-modules:
\[
    \cdots \longrightarrow Re_2
    \xrightarrow{\rho_1} Re_1
    \xrightarrow{\rho_0} Re_0
    \longrightarrow L \longrightarrow 0,
\]
where $\rho_i(x)=xa_i$ for every $i\geq 0$ and
$Re_0\longrightarrow L$ is the canonical projection.

Indeed, since $Re_{i+1}=Be_{i+1}\oplus Ba_{i+1}$,
$e_{i+1}a_i=a_i$ and $a_{i+1}a_i=0$, we have
\[
    \operatorname{Im}\rho_i=Ba_i,
    \qquad
    \ker\rho_i=Ba_{i+1}
\]
for every $i\geq 0$. Moreover, the kernel of the canonical
projection $Re_0\longrightarrow L$ is $Ba_0$.
Hence the sequence is exact. Since each $Re_i$ is a
projective left $R$-module, the above sequence is a
projective resolution of $L$ over $R$.

\begin{Proposition}\label{prop:gorenstein-injective}
The left $R$-module $G$ is Gorenstein injective.
\end{Proposition}

\begin{proof}
Let $E$ be an injective left $R$-module.
Applying $\Hom_R(-,E)$ to the projective resolution
of $L$ and using the natural isomorphisms of left
$B$-modules
\[
    \Hom_R(Re_i,E)\cong e_iE
    \qquad(i\geq 0),
\]
given by evaluation at $e_i$, we obtain an exact
sequence of left $B$-modules
\[
    0\longrightarrow\Hom_R(L,E)
    \longrightarrow e_0E
    \xrightarrow{a_0\cdot-}e_1E
    \xrightarrow{a_1\cdot-}e_2E
    \longrightarrow\cdots.
\]
Recalling the description of $P\otimes_R E$ from
Subsection~4.3, the above exact sequence induces
a quasi-isomorphism
\[
    \Hom_R(L,E)\longrightarrow P\otimes_R E,
\]
where $\Hom_R(L,E)$ is regarded as a complex
concentrated in degree zero.

Since $L\cong B$ as a right $B$-module, the functor
$L\otimes_B-$ is exact. Moreover, tensor--Hom
adjunction gives
\[
    \Hom_B(-,\Hom_R(L,E))
    \cong\Hom_R(L\otimes_B-,E).
\]
Since $E$ is injective over $R$, the latter functor
is exact. Hence $\Hom_R(L,E)$ is injective over $B$.

Since $U$ is K-injective over $B$, the above
quasi-isomorphism induces a quasi-isomorphism
\[
    \Hom_B^\bullet(P\otimes_R E,U)
    \longrightarrow
    \Hom_B(\Hom_R(L,E),U).
\]
By Lemma~\ref{lem:base-ring}, the latter complex
is exact. Hence, by \eqref{eq:tensor-hom}, the complex
\[
    \Hom_R(E,J)\cong
    \Hom_B^\bullet(P\otimes_R E,U)
\]
is exact.

Therefore $J$ is a totally acyclic complex of
injective left $R$-modules, and $G=Z^0(J)$ is
Gorenstein injective.
\end{proof}

\begin{Remark}
Let $B$ be an arbitrary nonzero commutative ring with
identity and let $R$ and $J$ be constructed as above.
The proof of Proposition~\ref{prop:gorenstein-injective}
shows that the vanishing condition of
Lemma~\ref{lem:base-ring} is sufficient for $J$ to be
totally acyclic over $R$. We observe that this condition
is also necessary.

Indeed, suppose that $J$ is totally acyclic over $R$
and let $W$ be an injective left $B$-module. Then
\[
    E=\operatorname{Hom}_B(R,W)
\]
is an injective left $R$-module, since the restriction
of scalars functor is exact. By adjunction, we have
isomorphisms of left $B$-modules
\[
\begin{aligned}
    \operatorname{Hom}_R(L,E)
    &=\operatorname{Hom}_R
    (L,\operatorname{Hom}_B(R,W))\\
    &\cong\operatorname{Hom}_B(L,W)\\
    &\cong\operatorname{Hom}_B(B,W)\\
    &\cong W.
\end{aligned}
\]
Consequently, arguing as in the proof of
Proposition~\ref{prop:gorenstein-injective}, we obtain
\[
\begin{aligned}
    \operatorname{Ext}_B^q(W,B)
    &\cong H^q\operatorname{Hom}_B(W,U)\\
    &\cong H^q\operatorname{Hom}_B^\bullet
    (P\otimes_R E,U)\\
    &\cong H^q\operatorname{Hom}_R(E,J)\\
    &=0
\end{aligned}
\]
for every $q\geq 0$, where the last equality follows
from the total acyclicity of $J$.
\end{Remark}

\subsection{Noninjectivity of \texorpdfstring{$G$}{G}}

\begin{Proposition}\label{prop:noninjectivity}
The left $R$-module $G$ is not injective.
\end{Proposition}

\begin{proof}
Recall that $L=Re_0/Ba_0$. Since $e_0L=L$ and
$e_iL=0$ for every $i>0$, and since $L\cong B$
as a left $B$-module, we have
\[
    P\otimes_R L\cong B[0]
\]
as complexes of left $B$-modules, where $B[0]$
denotes the complex consisting of $B$ in degree
zero and zero in all other degrees.

By \eqref{eq:tensor-hom}, we obtain
\[
    \begin{aligned}
    H^0\Hom_R(L,J)
    &\cong H^0\Hom_B^\bullet(P\otimes_R L,U)\\
    &\cong H^0\Hom_B(B,U)\\
    &\cong H^0(U)\\
    &\cong B\neq 0.
    \end{aligned}
\]

Suppose that $G$ is injective over $R$. Since $J$ is
totally acyclic, every cycle of $J$ is a Gorenstein
injective left $R$-module. Moreover, since $Z^0(J)=G$
is injective, every cycle of $J$ has finite injective
dimension over $R$. Hence, by the dual of
\cite[Proposition~2.27]{Holm}, every cycle of $J$ is
injective, and we easily deduce that $J$ is contractible.
Consequently, $\operatorname{Hom}_R(L,J)$ is contractible
and therefore
\[
    H^0\operatorname{Hom}_R(L,J)=0,
\]
a contradiction. Thus $G$ is not injective.
\end{proof}

\subsection{Main theorem}

Combining the preceding results, we obtain our main theorem.

\begin{Theorem}\label{thm:main}
There exists a left and right coherent ring $R$ and a
strongly FP-injective Gorenstein injective left $R$-module
$G$ which is not injective.
\end{Theorem}

\begin{proof}
By Proposition~\ref{prop:coherence} and the corollary
following it, the ring $R$ constructed in
Section~\ref{sec:construction} is left and right coherent.
By Proposition~\ref{prop:absolute-purity} and left
coherence of $R$, the left $R$-module $G$ is strongly
FP-injective. Finally, by
Propositions~\ref{prop:gorenstein-injective}
and~\ref{prop:noninjectivity}, $G$ is Gorenstein injective
but not injective.
\end{proof}

\section*{Acknowledgements}

The author acknowledges the use of ChatGPT (OpenAI) in the
initial development of the counterexample and its proofs,
as well as in the subsequent refinement of the mathematical
arguments and the preparation of the manuscript.
The author has critically examined and revised the arguments
and takes full responsibility for the mathematical content
and the final version of the paper.

\section*{Funding}

The author was supported by the Hellenic Foundation for Research
and Innovation (H.F.R.I.) under the ``3rd Call for H.F.R.I.
Research Projects to Support Faculty Members and Researchers'',
project number 24921.

\end{document}